\documentclass[a4paper,11pt,reqno, english]{article}
\usepackage{xstring}
\usepackage{hyperref}
\usepackage{amsmath,amssymb,amscd,amsthm,amsfonts}
\usepackage{graphicx,subcaption,enumitem}
\usepackage{dsfont}
\usepackage{tikz}
\usepackage[capitalise]{cleveref}
\usepackage{mathrsfs}
\usepackage{bm}
\usepackage{tikz-cd}

\usepackage{etoolbox}

\makeatletter
\apptocmd{\thebibliography}{
    \setlength{\itemsep}{2pt}
    \setlength{\parsep}{0pt}
    \setlength{\itemindent}{\leftmargin}
    \addtolength{\linewidth}{\leftmargin}
    \addtolength{\@totalleftmargin}{-\leftmargin}
    \setlength{\leftmargin}{0pt}
    \parshape 1 \@totalleftmargin \linewidth
}{}{}
\makeatother

\usepackage[margin=1in]{geometry}

\newcommand{\parag}[1]{\vspace{2mm}

\noindent{\bf #1} }

\newtheorem{theorem}{Theorem}[section]

\newtheorem{lemma}[theorem]{Lemma}
\newtheorem{corollary}[theorem]{Corollary}

\newcommand{\R}{\mathds{R}}

\newcommand{\pts}{\mathcal P}
\newcommand{\tr}{\operatorname{tr}}

\newcommand{\CDT}{\operatorname{CDT}}

\newcommand{\pgr}[1]{\operatorname{pg}(#1)}

\DeclareMathOperator{\pg}{pg}
\DeclareMathOperator{\cl}{clan}
\newcommand{\G}{{\mathcal G}}

\title{Constrained Delaunay Charging Schemes for Plane Graphs\thanks{
Some work on this project was done as part of the NYC Discrete Math REU, supported by the National Science Foundation award DMS-2349366 and by Jane Street.}}

\author{Rebecca Gabrielsson \thanks{Coe College, 1220 1st Ave NE, Cedar Rapids, IA 52402, United States, {\sl rebecca.m.gabrielsson@gmail.com}.} \and 
Adam Sheffer\thanks{Baruch College, City University of New York, One Bernard Baruch Way, New York, NY 10010, United States, {\sl adamsh@gmail.com}. Supported by PSC-CUNY Research Awards TRADB-55-232.}
\and
Pablo Sober\'on\thanks{Baruch College, City University of New York, One Bernard Baruch Way, New York, NY 10010, United States, {\sl psoberon@gc.cuny.edu}. Supported by NSF CAREER grant DMS-2237324 and a PSC-CUNY Track 1 award.}} 

\date{}

\begin{document}

\maketitle

\begin{abstract}
We introduce a cross-graph charging scheme based on constrained Delaunay triangulations.
We prove
that every set of $n$ points in the plane admits $O(162.23^n)$ plane graphs, improving the previous upper
bound of $O(187.53^n)$.
We also obtain upper bounds of $O(27.\overline{27}^n)$ for triangulations, $O(49.585^n)$ for plane spanning cycles, $O(128.242^n)$ for plane spanning trees, and $O(145.948^n)$ for plane forests.
\end{abstract}

\section{Introduction}

In mathematics, graphs are usually considered as abstract objects that can be drawn in many different ways.
This approach does not fit many of the real-world applications, where vertices have fixed positions in the plane. 
This has led to extensive study of graph where the vertices are fixed points and the edges are noncrossing straight-line segments.
Such graphs have several names, including \emph{plane graphs}, \emph{plane straight-line graphs} (PSLGs), \emph{crossing-free geometric graphs}, and more.
For surveys of the literature on such graphs, see for example \cite{GOThandbook,SUhandbook}.

One central question in the study of plane graphs is determining the largest number of plane graphs that can be drawn on any set of $n$ points in $\R^2$.
This quantity is of interest both mathematically and computationally, to determine the time complexity of various computational geometry algorithms.
Let $\pg(n)$ be the maximum number of plane graphs that can be drawn on a set of $n$ points, where the maximum is over all sets of $n$ points in $\R^2$.

The previous best bounds were $\pg(n)=O(187.53^n)$ by Sharir and Sheffer \cite{Sharir2013a} and $\pg(n)=\Omega(42.11^n)$ by Huemer, Pilz, and Silveira \cite{HPS19}. 
The first contribution of the current work is an improved upper bound for $\pg(n)$.

\begin{theorem} \label{th:pg(n)}
$\displaystyle \pg(n) = O(162.23^n)$.
\end{theorem}

A \emph{triangulation} of a planar point set $\pts$ is a plane graph where the convex hull of $\pts$ is partitioned into triangular faces.
Alternatively, a triangulation of $\pts$ is a plane graph on $\pts$ that is maximal, in the sense that no additional edges can be added.

Triangulations of finite sets of points in the plane are ubiquitous in discrete and computational geometry.  Understanding the combinatorial structure of triangulations is a problem that is motivated both by its combinatorial depth and its applications \cite{Bern2017, DeLoera2010}.  
Bounding the largest possible number $\tr(n)$ of triangulations of a planar point set of $n$ points is an important problem in the field.
In other words, $\tr(n)$ is the maximum number of triangulations any set of $n$ points in $\R^2$ has.

The previous best bounds were $\tr(n) < 30^n$ by Sharir and Sheffer \cite{Sharir2011}, and $\tr(n) = \Omega (9.083095^n)$ by Rutschmann and Wettstein \cite{Rutschmann2023}.  
The current work provides a new upper bound for $\tr(n)$.

\begin{theorem}\label{thm:main-triangulations}
    $\displaystyle
\tr(n) 
=O\!\left(\left(300/11\right)^n\right) = O\left((27.\overline{27})^n\right).$
\end{theorem}

A slightly more careful analysis of the proof of Theorem \ref{thm:main-triangulations} leads to the bound $\tr(n) 
=O\!\left(n^{-30/11}\left(\frac{300}{11}\right)^n\right)$.
We do not include that part, since we wish to focus on exponential improvements.

Many additional related problems have been studied, including the numbers of plane spanning trees, spanning cycles, and perfect matchings. 
For a more comprehensive list, see for example \url{https://adamsheffer.wordpress.com/numbers-of-plane-graphs/}.

Throughout this work, all point sets are in $\R^2$ and all graphs are plane graphs.
Let $\operatorname{sc}(n)$, $\operatorname{st}(n)$, and $\operatorname{cf}(n)$ denote, respectively, the largest possible number of plane spanning cycles, spanning trees, and cycle-free graphs that $n$ points can have.
Hoffmann et al.\ \cite{Hoffmann2013} proved that $\operatorname{st}(n) = O(4.7022^n \tr(n))$ and $\operatorname{cf}(n) =O( 5.3514^n \tr(n))$.
Sharir, Sheffer, and Welzl \cite{Sharir2013} proved that $\operatorname{sc}(n)=O(1.8181^n\tr(n))$.
By combining these results with Theorem \ref{thm:main-triangulations}, we get the following.

\begin{corollary}\label{cor:applications}
We have that $\operatorname{sc}(n) = O(49.585^n)$, that $\operatorname{st}(n) = O(128.242^n)$, and that $\operatorname{cf}(n) = O(145.948^n)$.
\end{corollary}

\begin{table}[htbp]
    \centering
    \begin{tabular}{|c|c|c|}
    \hline
        Parameter & This paper & Previous best bound \\
        \hline \hline
        $\pgr{n}$ &  $O(162.23^n)$ & $O(187.53^n)$  \cite{Sharir2013a} \\ \hline
         $\tr(n)$ &  $O(27.\overline{27}^n)$ & $O(30^n)$  \cite{Sharir2011} \\ \hline
        $\operatorname{sc}(n)$ & $O(49.585^n)$ & $O(54.543^n)$ \cite{Sharir2013} \\ \hline
        $\operatorname{st}(n)$ & $O(128.242^n)$ & $O(141.07^n)$ \cite{Hoffmann2013} \\ \hline
        $\operatorname{cf}(n)$ & $O(145.948^n)$ & $O(160.55^n)$ \cite{Hoffmann2013} \\ \hline 
    \end{tabular}
    \caption{Comparison of the results of the current work with earlier upper bounds.}
    \label{tab:placeholder}
\end{table}

Table \ref{tab:placeholder} compares the results of this work with the previous bounds.
Our largest improvement is for $\pg(n)$, which is our main focus and requires a more involved proof. 

The proofs of Theorems \ref{th:pg(n)} and \ref{thm:main-triangulations} are based on a charging scheme introduced by Sharir and Welzl \cite{Sharir2006a}, and refined by Sharir and Sheffer \cite{Sharir2011,Sharir2013a}.  
Sharir and Sheffer showed that any analysis of their charging scheme based on the maximum individual charge cannot improve upon the bound of $(28+17/28)^n$ on $\tr(n)$.

Our improvement for $\tr(n)$ comes from two main modifications to the charging schemes:  First, we use the uniqueness of constrained Delaunay triangulations of planar point sets to determine new rules for modifying charges.  Second, we optimize over the charges given to triangulations.  
The use of constrained Delaunay triangulations also makes the analysis much easier to manage, leading to a considerably shorter proof.

Our improvement for $\pg(n)$ combines the new bound for $\tr(n)$ with another modification to the charging scheme of \cite{Sharir2013a}. 
We perform the charging scheme of \cite{Sharir2013a} with modified initial charges. 
Then, we add an additional step of charge redistribution at the end. 
This additional step is again based on constrained Delaunay triangulations.

In Section \ref{sec:CDT}, we briefly review constrained Delaunay triangulations.
In Section \ref{sec:Tri}, we prove Theorem \ref{thm:main-triangulations}. 
Finally, in Section \ref{sec:PlaneGraphs} we prove Theorem \ref{th:pg(n)}.

\parag{Use of AI.} 
Introducing clans to improve the bound on $\pg(n)$ was done with no AI support.
However, AI was then used to improve the analysis and optimize the bound.
Similarly, the optimization of the weights and the construction of realizations of the trees $S_5$ and $S_6$ by convex polygons with legal internal diagonals were carried out with the assistance of ChatGPT 5.6. 
AI was also used to improve the writing and produce some of the figures.

\section{Constrained Delaunay triangulations} \label{sec:CDT}

\begin{figure}[h]
    \centering
    \includegraphics[width=0.88\linewidth]{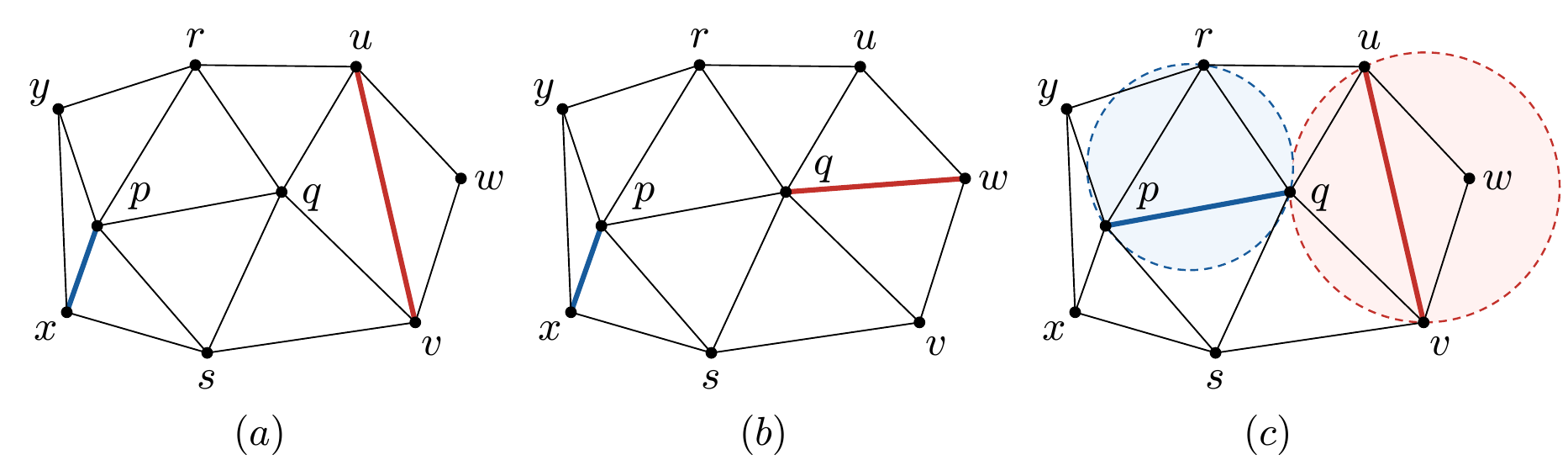}
    \caption{(a) The edge $(u,v)$ is flippable, but $(p,x)$ is not. (b) The triangulation obtained by flipping $(u,v)$. (c) The edge $(p,q)$ is locally Delaunay, but $(u,v)$ is not.}
    \label{fi:Flips}
\end{figure}

Consider a point set $\pts$ with no three collinear points. 
Let $T$ be a triangulation of $\pts$ and  let $e$ be an edge of $T$ that is not part of the convex hull.
Then $e$ is part of two triangles $\Delta_1,\Delta_2$ of $T$.
We say that $e$ is \emph{flippable} if the quadrilateral $\Delta_1\cup\Delta_2$ is convex.
If $e$ is flippable, then \emph{flipping} $e$ is the act of replacing it with the other diagonal of $\Delta_1\cup\Delta_2$.
See parts (a) and (b) of Figure \ref{fi:Flips}.

Consider a point set $\pts$, let $G$ be a plane graph on $\pts$, and let $T$ be a triangulation of $\pts$ that contains $G$.
Consider a flippable edge $(p,q)\in T$ and let $r,s$ be the vertices opposite to $(p,q)$ in the two triangles of $T$ that include $(p,q)$. 
We say that $(p,q)$ is \emph{locally Delaunay} when
$s$ is not in the interior of the circumcircle of $\triangle pqr$ (equivalently, $r$ is not in the interior of the circumcircle of $\triangle pqs$). 
See Figure \ref{fi:Flips}(c).

With $G$ and $T$ as above, we say that every edge of $G$ is a \emph{constrained edge} of $T$. 
We say that $T$ is a \emph{constrained Delaunay triangulation}, or \emph{CDT}, if the following conditions hold:
\begin{itemize}[noitemsep,topsep=1mm,leftmargin=5mm]
    \item All edges of $G$ are in $T$.
    \item All flippable edges of $T\setminus G$ are locally Delaunay.
\end{itemize}

When no four points are cocircular, the CDT of every plane graph is uniquely defined (for example, see \cite{Lee1986, Chew1989, Cheng2013}).  
In this case, we denote the CDT of a graph $G$ as $\CDT(G)$.

We say that an edge is \emph{legal} if it is a hull edge, an unflippable interior edge, or a flippable edge that is locally Delaunay. 
A triangulation containing all constraints is the CDT exactly when all unconstrained edges are legal.

\section{Triangulations} \label{sec:Tri}

In this section, we prove Theorem \ref{thm:main-triangulations}.
That is, we prove that $\tr(n)= O(27.\overline{27}^n)$.
Throughout the section, we present the steps of the charging scheme and analyze its results.

\parag{Preliminaries.} 
For a point set $\pts$, let $\tr(\pts)$ denote the number of triangulations of $\pts$.  
Without loss of generality, we may consider only point sets where no three are collinear and no four cocircular. 
Indeed, a sufficiently small perturbation preserves all plane graphs and all proper crossings. Since the union of any two distinct triangulations contains a proper crossing, after the perturbation these triangulations can be extended to distinct triangulations.
That is, such a perturbation cannot decrease the number of triangulations.
Thus, each plane graph $G$ on $\pts$ has a unique CDT with constraint set $E(G)$.

We fix a set $\pts$ of $n$ points and consider a triangle that contains $\pts$ in its interior.
Denoting the vertices of this triangle as $a,b,c$, we set $\pts^+ = \pts \cup \{a,b,c\}$. 
Since every triangulation of $\pts$ is contained in a triangulation of $\pts^+$, we have that $\tr(\pts)\le \tr(\pts^+)$.
Thus, it suffices to obtain an upper bound for $\tr(\pts^+)$.
Among all choices of $a,b,c$ for which $\pts^+$ is in general position, we choose one that maximizes $\tr(\pts^+)$.

We set $\tr^+(n)=\max_{|\pts|=n}\tr(\pts^+)$. 
In other words, this is the largest number of triangulations $n$ points can have after including the vertices of a bounding triangle. 

A \emph{vint} (short for Vertex IN Triangulation) is a pair $(p,T)$, where $T$ is a triangulation of $\pts^+$ and $p\in \pts$.
Intuitively, a vint is an instance of a point in a specific triangulation.
For example, extend the triangulations in Figure \ref{fi:Flips}(a) and Figure \ref{fi:Flips}(b) to a common enclosing triangle and call the results $G$ and $H$.
Then $(p,G)$, $(q,G)$, and $(p,H)$ are three distinct vints.
Note that the triangle vertices $a,b,c$ do not form vints.
The \emph{degree} of a vint $(p,T)$ is the degree of $p$ in $T$.
We also refer to a degree-$i$ vint as an $i$\emph{-vint}.

\parag{Placing initial charges.}
Let $\pts$ and $\pts^+$ be as before.
For a vint $u=(p,T)$ of degree $i$, we assign a charge of $c_i = \frac{71-10i}{11}$.
We note that vints of degree at least 8 receive a negative charge.

\begin{lemma}\label{lem:totalcharge}
Let $T$ be a triangulation of $\pts^+$, where $|\pts|\ge 1$.  
Then the sum of the charges on all vints of $T$ is at least $n + 30/11$.
\end{lemma}
\begin{proof}
We set $\lambda = 10/11$ and denote the charge of an $i$-vint as $1+\lambda(6-i)$.
The number of edges in a triangulation of $\pts^+$ is $3|\pts^+| - 6 = 3n+3$.  
Denoting the degree of a vertex $p$ in $T$ as $d_p$, we have that $d_a + d_b + d_c \ge 9$.  
Then,
\begin{align*}
    6n+6 & = d_a + d_b + d_c + \sum_{p \in \pts}d_p \\[2mm]
    6n - \sum_{p \in \pts}d_p & = d_a + d_b + d_c - 6  \ge 3. 
 \end{align*}
Multiplying both sides by $\lambda$ leads to
\[ \sum_{p \in \pts}\lambda (6-d_p) \ge 3\lambda. \] 
Adding $n$ to both sides, we get that
\[ \sum_{p \in \pts}(1+\lambda (6-d_p))  \ge n + 3\lambda. \]
We conclude that the sum of charges assigned to vints of $T$ is at least $n+3\lambda = n+30/11$.
\end{proof}

Let $C$ be the total charge of all vints from all triangulations of $\pts^+$. 
Lemma \ref{lem:totalcharge} implies that $C> tr(\pts^+)\cdot n$.

The charges $1+\lambda(6-i)$ may seem artificial, so we discuss this choice here. 
The additive constant $1$ leads to a total charge of at least $n+3\lambda$ in each triangulation. 
In addition, the linear dependence on $i$ and $\lambda$ allows us to use a linearity-of-expectation argument, making the rest of the analysis much easier. 
Sharir and Sheffer \cite{Sharir2011} used a charge of $7-i$, which is the case where $\lambda=1$. 
With our redistribution rule, this value of $\lambda$ only leads to the bound $\tr(n) \le 28^n$.
For additional information about the choice of constants, see Section \ref{sec:TriAdditional} below.

\begin{figure}[h]
    \centering
    \includegraphics[width=0.63\linewidth]{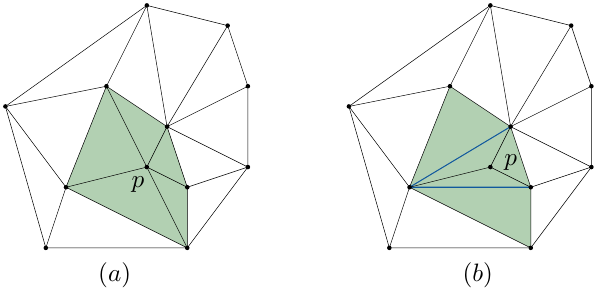}
    \caption{(a) The highlighted area is the hole of $(p,T)$. (b) To obtain the 3-vint that receives the charge of $(p,T)$ from part (a), we take the CDT of the hole and connect $p$ to the three vertices of the triangle that contains it.}
    \label{fig:hole}
\end{figure}

\parag{Redistributing the charge.}
Consider an $i$-vint $u=(p,T)$.  
The \emph{hole} $H(u)$ of $u$ is the union of all triangles of $T$ that contain $p$.  Alternatively, $H(u)$ is the connected region obtained by removing $p$ and its incident edges from $T$. 
For example, see Figure \ref{fig:hole}(a).

We now move all the charge to 3-vints, as follows. 
For any $i$-vint $u = (p,T)$, we remove $p$ and its incident edges from $T$.
This leads to the hole $H(u)$. 
We then add the edges of the unique CDT of $H(u)$, to obtain a triangulation of $P^+\setminus\{p\}$. 
We add $p$ and connect it to the three vertices of the containing triangle, to obtain a triangulation $T'$ of $\pts^+$ and a 3-vint $(p,T')$. 
We move all charge from $u$ to $(p,T')$.
See Figure \ref{fig:hole}.

We postpone the proof of the following lemma to Subsection \ref{sec:300/11}.

\begin{lemma}\label{lem:300/11}
    Let $\pts$ be a set of $n\ge1$ points. After the charges are moved as described above, every $3$-vint holds a charge of at most $300/11$.
\end{lemma}

\parag{Wrapping up.}
To complete the proof of Theorem \ref{thm:main-triangulations}, we choose a set $\pts$ of $n$ points that maximizes $\tr(\pts^+)$.
The following lemma is from \cite{Sharir2006a}. 
We prove it again here, since it illustrates a central idea of our analysis.

\begin{lemma}\label{lem:simple-ss}
For a fixed $p \in \pts$, 
the number of $3$-vints of the form $(p,T)$ is $\tr(\pts^+\setminus\{p\})$.
\end{lemma}
\begin{proof}
To prove the lemma, we introduce a bijection between the 3-vints of the form $(p,T)$ and the triangulations of $\pts^+\setminus\{p\}$.

For a 3-vint $(p,T)$ of $\pts^+$, by removing $p$ and its incident edges from $T$, we obtain a triangulation of $\pts^+\setminus\{p\}$.
In the other direction, given a triangulation of $\pts^+\setminus\{p\}$, by adding $p$ and connecting it to the vertices of the containing triangle, we obtain a 3-vint $(p,T)$ of $\pts^+$. 
Since the above operations are inverses of each other, we have a bijection between the 3-vints $(p,T)$ of $\pts^+$ and the triangulations of $\pts^+\setminus\{p\}$. 
\end{proof}

Let $N_3$ be the number of $3$-vints in all triangulations of $\pts^+$.
Recall that $C$ is the sum of the charge on all vints in all triangulations of $\pts^+$.
By Lemma \ref{lem:300/11}, we have that $C\le 300N_3/11$. 
Combining this with Lemma \ref{lem:simple-ss} leads to 
\begin{equation*}
C \le \frac{300}{11}N_3 = \frac{300}{11}\sum_{p\in \pts}\tr(\pts^+\setminus\{p\}) \le \frac{300}{11}\cdot n\cdot \tr^+(n-1).
\end{equation*}

By Lemma \ref{lem:totalcharge}, we have that $C> n\cdot tr(\pts^+)=n\cdot tr^+(n)$.
Combining this with the above upper bound for $C$ implies that
\[ n \cdot tr^+(n) < C \le \frac{300}{11}\cdot n\cdot \tr^+(n-1). \]
By canceling the $n$ factor on both sides, we obtain that $tr^+(n)<\frac{300}{11}\cdot \tr^+(n-1)$.

By repeatedly applying the above relation, we obtain that $tr^+(n)=O((300/11)^n)$.
Since $tr(n)\le tr^+(n)$, this completes the proof.

\subsection{Proof of Lemma \ref{lem:300/11}} \label{sec:300/11}

To complete the proof of Theorem \ref{thm:main-triangulations}, it remains to prove Lemma \ref{lem:300/11}.
To do so, we first define \emph{flip trees}, following Sharir and Sheffer \cite{Sharir2011}.

\begin{figure}[h]
    \centering
    \includegraphics[width=0.6\linewidth]{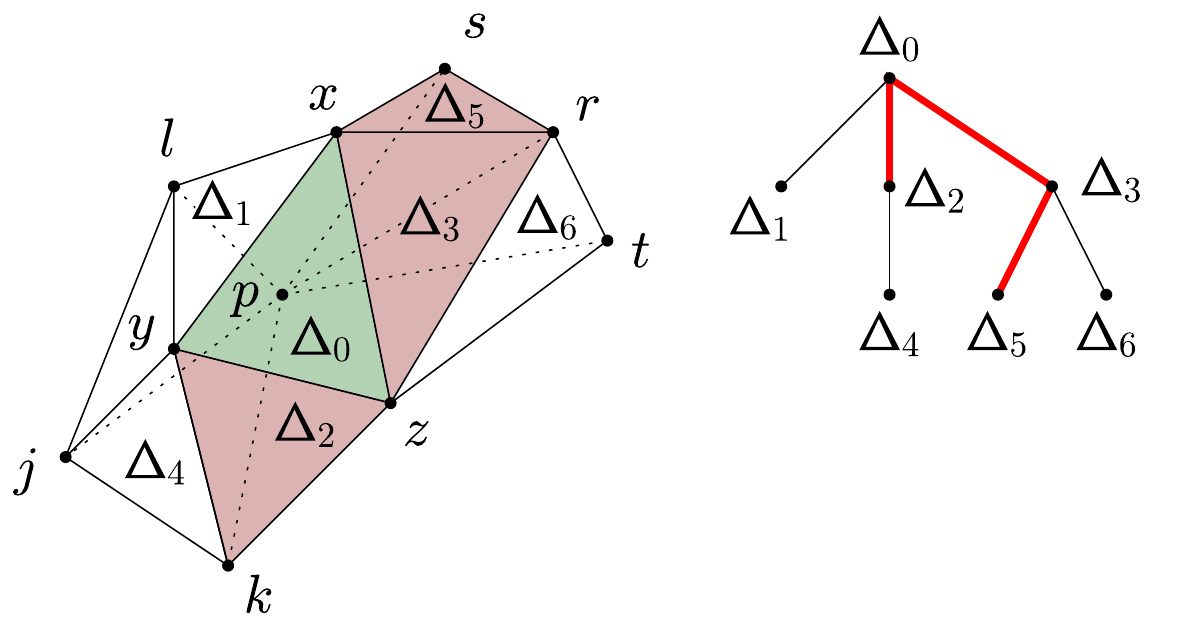}
    \caption{The flip tree of a vint with vertex $p$. The subtree consisting of the red edges corresponds to the $6$-vint whose hole is the union of the shaded triangles.}
    \label{fi:Flip-tree}
\end{figure}

The flip tree of a 3-vint $v=(p,T)$ is a rooted tree, with each vertex corresponding to a triangle of $T\setminus\{p\}$.
The root of the tree is the triangle $\Delta_0$ of $T\setminus\{p\}$ that contains $p$.
At most three other triangles share an edge with $\Delta_0$. 
Consider such a triangle $\Delta_1$ with vertices $x,y,\ell$, where $(x,y)$ is a side of $\Delta_0$. See Figure \ref{fi:Flip-tree}.
We add $\Delta_1$ as a child of $\Delta_0$ in the tree if $(x,y)$ intersects $(p,\ell)$.

Consider a non-root triangle $\Delta$ in the flip tree of $v$. 
The path from $\Delta_0$ to $\Delta$ in the tree can be thought of as a sequence of edge flips that eventually connect $p$ to all three vertices of $\Delta$.
After this sequence of flips, at most two remaining sides of $\Delta$ may lead to children of $\Delta$ in the tree. 
Consider such an edge $(z,r)$ that is not a convex hull edge. 
Let $\Delta'$ be the other triangle of $T\setminus\{p\}$ incident to $(z,r)$, and denote its third vertex by $t$.
We add $\Delta'$ as a child of $\Delta$ if $(z,r)$ intersects $(p,t)$. 
See Figure \ref{fi:Flip-tree}.
While the root of the tree may have up to three children, every other vertex has at most two children.

Consider the set of vints of $p$ that can be obtained by starting with $v$ and performing a sequence of flips, where each flip increases the degree of $p$.
There is a bijection between these vints and the subtrees of the flip tree of $v$ that contain the root $\Delta_0$.
A subtree with $i$ edges corresponds to an $(i+3)$-vint. 
This is because $v$ is a $3$-vint, and every tree node added corresponds to one more flip. 

By the above, each edge of the flip tree corresponds to an edge of $T$. 
This is the edge of $T$ that is flipped when adding the tree edge to our subtree.
In Figure \ref{fi:Flip-tree}, the edge between $\Delta_3$ and $\Delta_5$ corresponds to the edge $xr$.

Set $D=T\setminus\{p\}$. 
Each edge of the flip tree corresponds to the common edge of two triangles of $D$. This is the edge that is flipped when adding the tree edge to our subtree. 
In Figure \ref{fi:Flip-tree}, the edge between $\Delta_3$ and $\Delta_5$ corresponds to the edge \(xr\).

We say that an edge of the flip tree is legal if the corresponding edge is legal in $D$. 
Let $R(v)$ be the largest subtree of the flip tree of $v$ that contains the root and consists only of legal edges.

\begin{lemma}
Let $v=(p,T)$ be a 3-vint. 
Then there is a bijection between the vints that send charge to $v$ and the subtrees of $R(v)$ that contain the root.   
\end{lemma}
\begin{proof}
Let $F$ be a subtree of the flip tree of $v$ that contains the root, and let $u_F$ be the corresponding vint. 
The union of the triangles corresponding to the nodes of $F$ is the hole $H(u_F)$.

The edges of $F$ correspond to the internal diagonals of a triangulation of $H(u_F)$. Each such diagonal has the same two incident triangles as in $T\setminus\{p\}$.
Thus, by the charge transfer rule, $u_F$ sends its charge to $v$ if and only if every edge of $F$ is legal.

In the other direction, suppose that a vint $u$ sends its charge to $v$. 
Then $T\setminus\{p\}$ contains the CDT of $H(u)$.
Root the dual tree of this CDT at $\Delta_0$. 
For every child triangle $xyz$ sharing the edge $xy$ with its parent, the segment $pz$ crosses $xy$, since $pz$ lies in $H(u)$ and $xy$ separates $p$ from $z$. 
Thus, this dual tree is a subtree of the flip tree of $v$, and all its edges are legal.
\end{proof}

Let $\Pi$ be the set of subtrees of $R(v)$ that contain the root.
For $\tau \in \Pi$, let $e(\tau)$ be the number of edges in $\tau$.
Then the charge of the vint corresponding to $\tau$ is $(71-10(3+e(\tau)))/11= (41-10e(\tau))/11$. 
Thus, to complete the proof of Lemma \ref{lem:300/11}, it remains to show that 
\begin{equation*} 
\sum_{\tau \in \Pi} (41 - 10e(\tau)) \le 300. 
\end{equation*}

Next, we pick $\tau \in \Pi$ uniformly at random. 
Then, we may think of $e=e(\tau)$ as a random variable.
We rewrite the above goal inequality as 
\[ 
|\Pi|\cdot (41- 10\cdot \mathds{E}(e)) = \frac{|\Pi|}{|\Pi|}\cdot \sum_{\tau \in \Pi} (41 - 10e(\tau))=\sum_{\tau \in \Pi} (41 - 10e(\tau)) \le 300. 
\]

Set $m = e(R(v))$.
We first show that $\mathds{E}(e) \ge m/2$.  In other words, in expectation, a uniformly chosen subtree from $\Pi$ has at least half the edges of $R(v)$.

We recall that a binary branch is a rooted tree, where the root has at most one child and every other vertex at most two. 
Then $R(v)$ is the union of three branches with the same root. 
Some of these branches may consist only of this root.

Let $B$ be one of these three branches. When uniformly choosing a tree from $\Pi$, we independently choose a uniformly random subtree containing the root from each branch. 
Denote the number of edges in $B$ by $m_B$, and let $e_B$ be the number of edges chosen from $B$.

\begin{lemma} \label{le:m_B/2}
$\displaystyle \mathds{E}(e_B)\ge m_B/2$.
\end{lemma}
\begin{proof}
We prove the claim by induction on $m_B$.
For the induction base, when $m_B=0$, we immediately have that $\mathds{E}(e_B)\ge 0$.

For the induction step, fix $m_B\ge 1$ and assume that the claim holds for every smaller value of $m_B$.
Let $c$ be the unique child of the root of $B$. 
Then $c$ has at most two children.
We define new branches $B_1$ and $B_2$, in the same way as $B$ but with $c$ as the root of the branches.
Let $m_1$ and $m_2$ be the numbers of edges in $B_1$ and $B_2$, respectively. 
By definition, $m_1+m_2=m_B-1$.

Conditionally on taking the edge between the root and $c$, we independently choose a uniformly random subtree containing $c$ from each of $B_1$ and $B_2$. 
By the induction hypothesis, we have that 
    \[
\mathds{E}(e_B\ |\ e_B>0)\ge  1 + \frac{m_1}{2} + \frac{m_2}{2} = \frac{m_B+1}{2}.
    \]

Let $s$ be the number of subtrees of $B$ containing the root and at least one edge. We have $s\geq m_B$, since each edge of $B$ determines a distinct path from the root ending with that edge.
We thus have that
\[ \mathds{E}(e_B) \ge \frac{s}{s+1}\cdot \frac{m_B + 1}{2} \ge \frac{m_B}{m_B+1}\cdot \frac{m_B + 1}{2} = \frac{m_B}{2}. \]
This completes the induction step.
\end{proof}

Summing Lemma \ref{le:m_B/2} over all  branches (at most three) leads to $\mathds{E}(e) \ge m/2$.
This in turn implies that 
\[
|\Pi| (41- 10\cdot \mathds{E}(e)) \le |\Pi| (41- 5m).
\]
When $m \ge 9$, the above upper bound is negative. 
It remains to consider the case of $m\le 8$.

Let $M_k$ be the maximum number of subtrees containing the root that a binary branch with $k$ edges can have. 
Since this includes the subtree that is just the root, $M_0 = 1$. 
For $k>0$, we have the recurrence relation $M_k = 1 + \max_{a+b=k-1}M_aM_b$.  
Here, we consider a branch $B$ and let $a$ and $b$ denote the respective numbers of edges in the two branches rooted at the unique child of the root of $B$. 
Table \ref{tab:Mk} lists the values of $M_k$ for $0\le k \le 8$, as computed using the above recurrence relation.

\begin{table}[htbp]
    \centering
    \begin{tabular}{|c||c|c|c|c|c|c|c|c|c|}
    \hline
        $k$ & 0 & 1 & 2 & 3 & 4 & 5 & 6 & 7 & 8 \\
        \hline
        $M_k$ & 1 &2 & 3 & 5 & 7 & 11 & 16 & 26 & 36 \\ \hline
    \end{tabular}
    \caption{Values of $M_k$ for $0\le k \le 8$.}
    \label{tab:Mk}
\end{table}

We recall that $R(v)$ is the union of three branches. 
Let $a,b,c$ be the numbers of edges in the three branches, respectively. 
Then $a+b+c = m$ and $|\Pi|\le M_aM_bM_c$.  We accordingly define $A(m) = \max_{a+b+c=m}M_aM_bM_c$.  
This leads to the values of Table \ref{tab:real-values}.

\begin{table}[htbp]
    \centering
    \begin{tabular}{|c||c|c|c|c|c|c|c|c|c|}
    \hline
        $m$ & 0 & 1 & 2 & 3 & 4 & 5 & 6 & 7 & 8 \\
        \hline
        $A(m)$ & 1 &2 & 4 & 8 & 12 & 20 & 30 & 50 & 75 \\
        $A(m)(41-5m)$ & 41 & 72 & 124 & 208 & 252 & 320 & 330 & 300 & 75  \\ \hline
    \end{tabular}
    \caption{Values of $A(m)$ and $A(m) (41-5m)$ for $0\le m \le 8$.}
    \label{tab:real-values}
\end{table}

The values of Table \ref{tab:real-values} show that each 3-vint receives a charge of at most $330/11=30$.
This already recovers the bound of Sharir and Sheffer.
To obtain the improved bound of $300/11$, we analyze more carefully the cases of $m=5$ and $m=6$.

\parag{Trees with five edges.}
We consider the case where $m=5$.
Since $|\Pi|$ is the product of three numbers, each between $1$ and $11$, we note that $|\Pi|\neq 19$.
This means that, if $|\Pi|<20$, then $|\Pi|\le 18$.
In this case, $|\Pi|(41-5m)\le 18 (41-25) =  288$.
Thus, it remains to consider the case where $|\Pi|=20$.

\begin{figure}[h]
    \centering
    \includegraphics[width=0.53\linewidth]{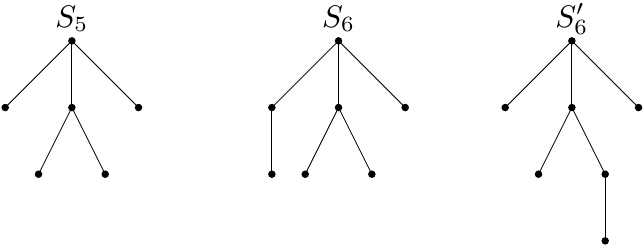}
    \caption{The three exceptional rooted trees.}
    \label{fig:special}
\end{figure}

The only rooted tree $R(v)$ with five edges and 20 subtrees containing the root is isomorphic to $S_5$ in Figure \ref{fig:special}.
The expected number of edges in a branch with one edge is $1/2$.
The expected number of edges in the larger branch is $(0+1+2+2+3)/5 = 8/5$.
Combining the above leads to $\mathds{E}(e) = 1/2+1/2+ 8/5 = 13/5$.
Thus, for $S_5$, we have that
\[
|\Pi| (41- 10\mathds{E}(e)) = 20 \left(41-10\cdot \frac{13}{5}\right) = 20 (41-26) = 300.
\]

\parag{Trees with six edges.}
We consider the case where $m=6$.
When $|\Pi|\le 27$, we get that $|\Pi|(41-5m)\le 297$, so we may assume that $|\Pi|\ge 28$.
The only rooted trees $R(v)$ with six edges and at least 28 subtrees containing the root are isomorphic to $S_6$ or $S_6'$ in Figure \ref{fig:special}.

The tree $S_6$ has branches with $1,2$, and $3$ edges, respectively, where the branch with $3$ edges is a fork.
It has 30 subtrees that contain the root.
The expected numbers of edges in each branch are $1/2$, $1$, and $8/5$, respectively.
Combining these leads to 
$\mathds{E}(e) = 1/2 + 1 +8/5 = 31/10$.  
Thus, for $S_6$, we have that
\[
|\Pi| (41- 10\mathds{E}(e)) = 30 \left(41-10\cdot \frac{31}{10}\right) = 300.
\]

The tree $S'_6$ has two branches with one edge and a four-edge branch with seven subtrees that contain the root. 
That is, in this case there are 28 subtrees.
The three branches have expected numbers of edges of $1/2$, $1/2$, and $15/7$, respectively.
We get that $\mathds{E}(e) = 1/2 + 1/2 + 15/7 = 22/7$.  
Thus, for $S_6'$, we have that
\[
|\Pi| \left(41- 10\mathds{E}(e)\right)= 28 \left(41-\frac{220}{7}\right) = 268.
\]
This completes the proof of Lemma \ref{lem:300/11}, which in turn completes the proof of Theorem \ref{thm:main-triangulations}.

\subsection{Additional information} \label{sec:TriAdditional}

We can now say more about the choice of constants in the proof of Theorem \ref{thm:main-triangulations}.
Setting $\lambda = 1$ leads to the charge given by Sharir and Sheffer \cite{Sharir2011}. 
In the above proof, these charges lead to the weaker bound $\tr(n)=O(28^n)$.
We optimized $\lambda$ to obtain a stronger bound, as follows.

When $i$-vints receive a charge of $1+\lambda(6-i)$, a variant of the above analysis shows that the 3-vints corresponding to the trees $S_5$ and $S_6$ receive charges of $20+8\lambda$ and $30-3\lambda$, respectively.
Equating these two charges gives $\lambda=10/11$. 
We now show that both values are attained for this choice of $\lambda$. 
That is, for each $i\in\{5,6\}$ we construct a 3-vint $v_i$ with $R(v_i)\cong S_i$. 
Thus each of these 3-vints receives a total charge of $300/11$.

\begin{figure}[htp]     \centering
    \includegraphics[width=16cm]{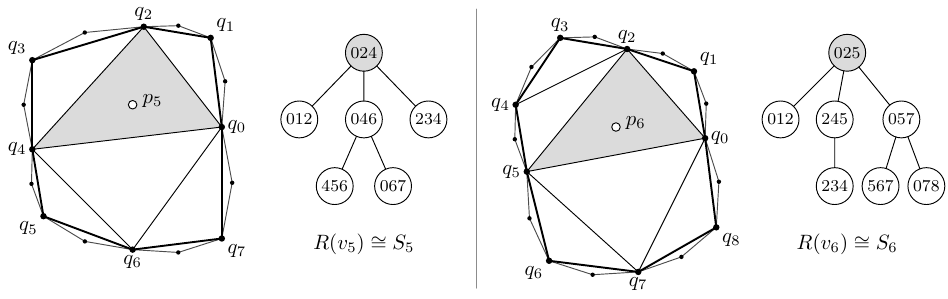}
\vspace{-2mm}    
    
    \caption{Realizations of $R(v_5)\cong S_5$ and $R(v_6)\cong S_6$. 
    The shaded triangles are the root triangles. 
    The heavy polygon sides are illegal before inserting $p_i$, so the exterior triangles contribute no nodes to $R(v_i)$.} \label{fi:TwoTrees}
\end{figure}

A computer-assisted search, aided by an AI model, produced explicit point configurations realizing the two extremal rooted trees $S_5$ and $S_6$.
In each case, the relevant edges of the rooted tree correspond to diagonals that are legal.
See Figure \ref{fi:TwoTrees}.

For $S_5$, take the points $q_0,\dots,q_7$ in counterclockwise order,
with coordinates
\[
\begin{array}{c|rrrrrrrr}
 i&0&1&2&3&4&5&6&7\\ \hline
 x_i&8&7&1&-9&-9&-8&0&8\\
 y_i&1&9&10&7&-1&-7&-10&-9
\end{array}
\]
and use the triangulation
\[
\mathcal T_5=\{[024],[012],[234],[046],[456],[067]\},
\]
where $[ijk]=\triangle q_iq_jq_k$. Let $p_5=(0,3)$, which lies in the
root triangle $[024]$. Then the rooted dual of $\mathcal T_5$, rooted at
$[024]$, has shape $S_5$.

For $S_6$, take the points $q_0,\dots,q_8$ in counterclockwise order,
with coordinates
\[
\begin{array}{c|rrrrrrrrr}
 i&0&1&2&3&4&5&6&7&8\\ \hline
 x_i&8&7&1&-5&-9&-8&-6&2&9\\
 y_i&0&6&8&9&3&-3&-11&-12&-8
\end{array}
\]
and use the triangulation
\[
\mathcal T_6=\{[025],[012],[245],[234],[057],[567],[078]\}.
\]
Let $p_6=(0,1)$, which lies in the root triangle $[025]$. Then the
rooted dual of $\mathcal T_6$, rooted at $[025]$, has shape $S_6$.  

For each configuration, we ensure that $R(v_i)$ contains no additional edges, as follows.
For every polygon side $(x,y)$, place an additional point $z$ just outside the polygon near the midpoint
of $(x,y)$. 
If $xyw$ is the incident inner face, choose $z$ inside its circumdisk, with $(w,z)$ crossing $(x,y)$.
This is possible because the open chord lies strictly inside the disk. 
Make the exterior triangles $xyz$ thin enough to be pairwise interior-disjoint. Finally, enclose the construction in a triangle and complete it to a triangulation retaining all prescribed faces. 
Each polygon side is now flippable and fails the local Delaunay test. 
Inserting $p_i$ into the root face and connecting it to its three vertices therefore yields a 3-vint $v_i$ with $R(v_i)\cong S_i$.

\section{Plane graphs}\label{sec:PlaneGraphs}

In this section, we prove Theorem \ref{th:pg(n)}.
We first recall tools and definitions that we will rely on. 
For a point set $\pts$, let $\pg(\pts)$ denote the number of plane graphs that can be drawn on $\pts$.
That is, $\pg(n) = \max_{|\pts|=n}\pg(\pts)$.  
Let $\pg_c^{\ge}(\pts)$ denote the number of plane graphs on $\pts$ that have at least $c|\pts|$ edges.

We set
\[ B(c) = \frac{5^{5/2}}{ 8(c +t-1/2)^{c+t-1/2}(3 - c-t)^{3-c-t}(2t)^t(1/2 - t)^{1/2-t}} ,\] 
where $t = \frac{1}{2} \left(\sqrt{(7/2)^2+3c+c^2}-5/2-c\right)$.
In the $O^*(\cdot)$-notation, in addition to hiding constant factors, we also hide polynomial factors. 
We use the $O^*(\cdot)$-notation to focus on the exponential part of our bound.
The following result is from \cite{Hoffmann2013}.

\begin{theorem} \label{th:ManyEdges}
Every set $\pts$ of $n$ points and $c\ge 19/12$ satisfy that $\displaystyle \pg_c^\ge(\pts)=O^*\left(B(c)^n\cdot \tr(\pts)\right)$.
\end{theorem}

We are now ready to prove our main theorem.
We first recall the statement of this result. 
\vspace{2mm}

\noindent {\bf Theorem \ref{th:pg(n)}.}
$\displaystyle \pg(n) = O(162.23^n)$.

\begin{proof}
As in the proof of Theorem \ref{thm:main-triangulations}, we may consider only point sets where no three are collinear and no four cocircular. 
Thus, each plane graph $G$ has a unique CDT with constraint set $E(G)$.

We fix a set $\pts$ of $n$ points and consider a triangle that contains $\pts$ in its interior.
Denoting the vertices of this triangle as $o_1,o_2,o_3$, we set $\pts^+ = \pts \cup \{o_1,o_2,o_3\}$. 
Since every plane graph on $\pts$ is contained in a plane graph of $\pts^+$, we have that $\pg(\pts)\le \pg(\pts^+)$.
Thus, it suffices to obtain an upper bound for $\pg(\pts^+)$.
Among all choices of $o_1,o_2,o_3$ for which $\pts^+$ is in general position, we choose one that maximizes $\pg(P^+)$.
We set $\pg^+(n)=\max_{|\pts|=n}\pg(\pts^+)$. 
In other words, this is the largest number of plane graphs $n$ points can have after including the vertices of a bounding triangle. 

\begin{figure}[htbp]
    \centering
    \includegraphics[height=1.24in]{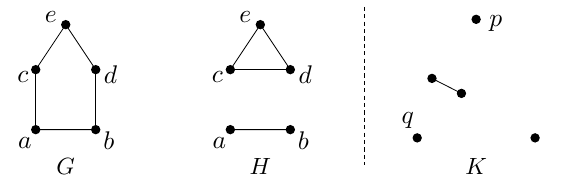}
    \caption{Examples where we did not add a bounding triangle. 
    Left: The vings $(a,G)$, $(a,H)$, and $(b,G)$ are distinct. Right: The ving $(p,K)$ has visibility 3. In particular, the edge $(p,q)$ cannot be added.}\label{fig:vings}
\end{figure}

For a point set $\pts$, let $\G(\pts)$ be the set of plane graphs drawn on $\pts^+$.
A ving (short for Vertex IN Graph) is a pair $(p,G)\in \pts\times \G(\pts)$.
Intuitively, a ving is an instance of a point in a specific graph.
For example, see the left side of Figure \ref{fig:vings}.
We say that $(p,G)\in \pts\times \G(\pts)$ is an $i$\emph{-ving} if $p$ has degree $i$ in $G$.
On the left side of Figure \ref{fig:vings}, $(a,G)$ is a 2-ving and $(a,H)$ is a 1-ving.
Note that $o_1,o_2,o_3$ do not form vings.

The \emph{visibility} of a ving $(p,G)$ is the number of points $q\in \pts^+\setminus\{p\}$ such that $(p,q)$ is not in $G$ and can be added to $G$ without intersecting other edges. 
For example, see the right-hand side of Figure \ref{fig:vings}.

An \emph{x-ving} is a ving with visibility $0$.
That is, no additional edges can be added at $p$. 
On the left side of Figure \ref{fig:vings}, $(e,H)$ is an x-ving, but not $(e,G)$.

\parag{Proof by induction.} 
We prove by induction on $n$ that $ 
\pg^+(n)\le \alpha\cdot162.227^n$, 
for a sufficiently large constant $\alpha$. For the induction base, we fix a sufficiently large constant $n_0$. 
The claim holds for every $n\le n_0$ by taking $\alpha$ sufficiently large.

For the induction step, we assume that $\pg^+(n-1) \le \alpha \cdot 162.227^{n-1}$.
Let $\pts$ be a set of $n$ points that maximizes $\pg(\pts^+)$.
In other words, $\pg(\pts^+)=\pg^+(n)$.
We fix $c\approx 2.05$. 
We explain our choice of \(c\) towards the end of the proof.
We also set $a= (149/15 - 4c)/2 \approx 0.86546$.

First, we give a charge to each ving $v=(p,G)\in \pts\times \G(\pts)$.
Denote the degree of $p$ in $G$ as $i$ and let $m_G$ denote the number of edges in $G$.
Then $v$ receives a charge of $a+\frac{2m_G}{n}-i$.

Consider a graph $G\in \G(\pts)$ with $m_G$ edges.
Let $v_i(G)$ denote the number of vertices of degree $i$ in $G$, ignoring $o_1,o_2,o_3$.
The sum of the charge of all vings of $G$ is   
\[ \sum_{i\ge 0} \left(v_i(G)\cdot \left(a + \frac{2m_G}{n} - i\right)\right)  = \left(a + \frac{2m_G}{n}\right)\sum_{i\ge 0} v_i(G) - \sum_{i\ge 0} i v_i(G).\]
Since we ignore the three vertices of the bounding triangle, we have that $\sum_i v_i(G) =n$ and $\sum_i iv_i(G) \le 2m_G$.
Thus, the sum of the charge of all vings in $G$ is at least
\[ \left(a + \frac{2m_G}{n}\right)\cdot n - 2m_G = an. \]

Let $C$ be the total charge summed over all vings of $\pts\times \G(\pts)$.
Since the total charge in each graph of $\G(\pts)$ is at least $an$, we have that $C\ge an\cdot \pg(\pts^+)=an\cdot \pg^+(n)$.

\begin{figure}[htbp]
    \centering
    \includegraphics[height=1in]{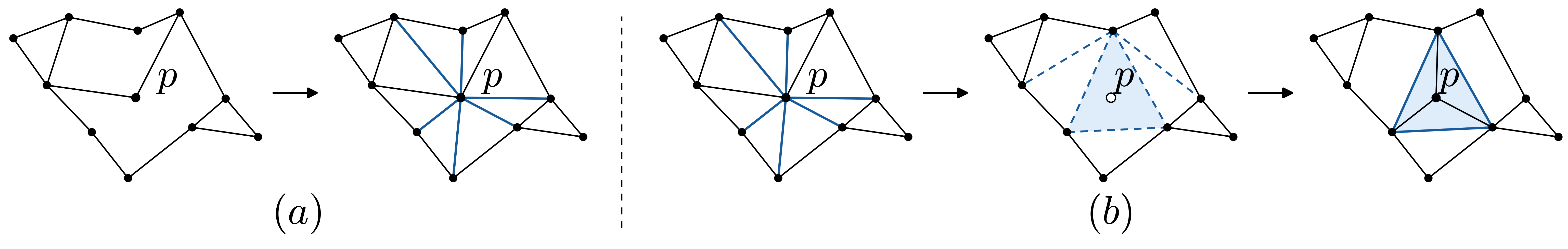}
    \caption{(a) First redistribution step: A 2-ving that gives its charge to an x-ving. (b) Second redistribution step: An $x_8$-ving and the $x_3$-ving representative of its clan.}\label{fi:Process}
\end{figure}

\parag{Redistributing the charge.}
Consider a ving $(p,G)\in \pts\times\G(\pts)$.
Let $G'$ be the graph that is obtained by adding to $G$ an edge between $p$ and every visible vertex. 
For example, see Figure \ref{fi:Process}(a).
We note that $(p,G')$ is an x-ving. 
Then $(p,G)$ moves its entire charge to $(p,G')$.
We repeat this for all vings of $\pts\times\G(\pts)$.
Thus, now only x-vings have a nonzero charge.

We refer to an x-ving of degree $i$ as an $x_i$-ving.
Consider an $x_d$-ving $v=(p,G)$, where $G$ has $m_G$ edges.
The number of $i$-vings that send their charge to $v$ is $\binom{d}{i}$.
Each such $i$-ving belongs to a graph with $m_G-d+i$ edges.
Thus, after the charge redistribution, $v$ has a charge of
    \[
    \sum_{0 \leq i \leq d} \binom{d}{i} \left(a + \frac{2(m_G -d+ i)}{n} - i\right) = \left(a + \frac{2(m_G-d)}{n}\right) \sum_{0 \leq i \leq d} \binom{d}{i} - \left(1-\frac{2}{n}\right)\sum_{0 \leq i \leq d} \binom{d}{i} i.
    \]
    
We recall the binomial identities $\sum_{0\le i \le d}\binom{d}{i} = 2^d$ and $\sum_{0\le i \le d}\binom{d}{i}\cdot i = d\cdot 2^{d-1}$.
By combining the above, we get that $v$ has a charge of 
\begin{equation} \label{eq:FirstRedist}
    \left(a + \frac{2(m_G-d)}{n}\right) \cdot 2^d - \left(1-\frac{2}{n}\right)d \cdot 2^{d-1} = 2^{d-1} \left(2a + \frac{4m_G-2d}{n} - d\right).
\end{equation}
    
We conclude that different x-vings may receive very different amounts of charge.
To decrease the maximum amount of charge that an x-ving may have, we perform a second step of charge redistribution. 
In this step, we move charge across different x-vings. 
All other vings remain with no charge.

\parag{A second charge redistribution.}
We now partition the x-vings into \emph{clans}, such that each x-ving belongs to exactly one clan.  
For an x-ving $v=(p,G)$, we consider the triangulation
\[
   T(v)=\CDT(G'),
\]
where $G'$ is the graph obtained by removing $p$ and its incident edges from $G$.

Let $\Delta(v)$ be the unique triangle of $T(v)$ that contains $p$. 
Let $G_v$ be the graph obtained by adding $\Delta(v)$ to $G$, while removing all the edges that properly cross a side of $\Delta(v)$.
For example, see Figure \ref{fi:Process}(b).
If a side of $\Delta(v)$ is already in $G$, we do not add another parallel edge.
That is, $G_v$ is not a multigraph.
We define
\[
   \cl(v)=
   \bigl(p,G_v\bigr).
\]
Since $G'$ is contained in $T(v)$, every edge of $G$ that properly crosses a side of $\Delta(v)$ is incident to $p$. 
Moreover, since $v$ is an x-ving, $p$ is adjacent to all three vertices of $\Delta(v)$. 
Thus, $\cl(v)$ is an $x_3$-ving.

If an edge $e$ of $\Delta(v)$ was not already present in $G$, then it is an
unconstrained, legal edge of $T(v)$.  
Adding it as a
constraint therefore leaves the constrained Delaunay triangulation
unchanged.  It follows from the local characterization of constrained
Delaunay triangulations that $\cl(\cdot)$ is idempotent.

Next, consider an $x_3$-ving $v=(p,G)$ such that $v=\cl(v)$.   
Let $S_v$ be the set of edges of the triangle $\Delta(v)$ that are legal in $T(v)$.
The clan of $v$ consists of all x-vings of the form $(p,H)$, where $H$ is obtained by removing a subset of $S_v$ from $G$ and connecting $p$ to all newly visible vertices. 
See Figure \ref{fi:Process}(b).
Indeed, deleting any subset of legal edges
leaves $T(v)$ as the CDT.
Conversely, every member $u$ of the clan of $v$ satisfies $T(u)=T(v)$, since adding the missing sides of $\Delta(u)$ leaves the CDT unchanged. 
Thus, only legal sides of $\Delta(v)$ can be missing, and the edges incident to $p$ are uniquely determined by the requirement that $u$ is an x-ving.

\begin{figure}[htbp]
    \centering
    \includegraphics[height=1.2in]{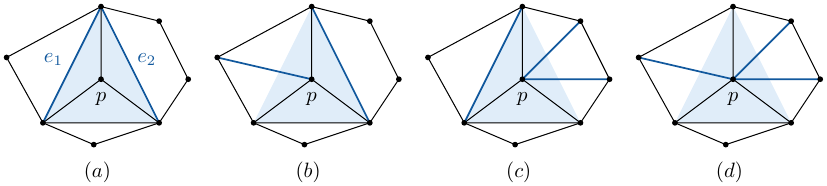}
    \caption{A clan with four members. In this example, $S_v=\{e_1,e_2\}$, $r_1=1$, and $r_2=2$.}\label{fi:clan}
\end{figure}

We set $g=|S_v|$ and note that $g\le 3$.
We write $S_v = \{e_1,\ldots, e_g\}$.
Let $r_i$ be the number of additional vertices that
become visible from $p$ when $e_i$ is removed from $G$.
For a set of indices $I\subseteq \{1,\dots, g\}$, we consider the clan member that is obtained by removing the edges with indices from $I$. 
It follows that this clan member has degree $d_I=3+\sum_{i\in I}r_i$.
Indeed, any segment connecting $p$ to a vertex outside $\Delta(v)$ crosses exactly one side of $\Delta(v)$.
For example, see Figure \ref{fi:clan}.

Fix a set of indices $I\subseteq \{1,\dots, g\}$ and let $u=(p,H)$ be the corresponding clan member.
Set $R_I=\sum_{i\in I}r_i = d_I-3$ and let $m_G$ be the number of edges in $G$.  
Then $H$ has $m_G+R_I-|I|$ edges.
By \eqref{eq:FirstRedist}, after the first charge redistribution, $u$ has a charge of
\[ 2^{R_I+2} \left(2a + \frac{4(m_G+R_I-|I|)-2(R_I+3)}{n} - (R_I+3)\right). \]

We take the total charge of the $2^g$ clan members and redistribute it evenly among them. 
Each member of the clan receives a charge of
\begin{equation}  \label{eq:ClanMember}  
\frac{1}{2^g}\sum_{I\subseteq \{1,\ldots,g\}} 2^{R_I+2} \left(2a - R_I-3 + \frac{4m_G+2R_I-4|I|-6}{n} \right)  \end{equation}

\parag{Bounding the charge on an x-ving in a non-dense clan.}
We now assume that the graph $G$ of the clan representative has $m_G\leq c(n+3)$ edges and show that, after the second charge redistribution step, each $x$-ving of the clan has a charge of at most $702/5+O(1/n)$.

First, we claim that we may assume that $0\leq r_i\leq 6$ for each $i$. 
Indeed, since $m_G\leq c(n+3)$, the expression in parentheses in \eqref{eq:ClanMember} is at most
\[
2a+4c-R_I-3+\frac{12c+2R_I-6}{n}.
\]
For sufficiently large \(n\), this expression is decreasing in \(R_I\) and is negative when \(R_I=7\), since \(2a+4c=149/15<10\). Thus, all terms involving an index \(i\) with \(r_i\geq 7\) are negative and may be omitted when obtaining an upper bound.
(If $g'$ indices remain, the resulting upper bound is $2^{g'-g}$ times the corresponding average over these indices, so it suffices to obtain a positive upper bound for this average.)

We set 
\[
   A=2a+4c
   \qquad\text{and}\qquad
   q_A(d)=2^{d-1}(A-d).
\]
By the assumption $r_i\le 6$, we have that $R_I\le 18$.
Then, the charge on each clan member from \eqref{eq:ClanMember} is at most
\[ \frac{1}{2^g}\sum_{I\subseteq \{1,\ldots,g\}} q_A(R_I+3)+O(1/n). 
 \]

By our choice of $a$, we have $A=149/15$. Below, we explain this choice. 
A direct computation gives that
\begin{equation}\label{eq:clan-bound}
   \frac{1}{2^g}
   \sum_{I\subseteq[g]}
   q_A\left(3+\sum_{i\in I}r_i\right)
   \leq
   \frac{702}{5}.
\end{equation}

The bound of \eqref{eq:clan-bound} was obtained by checking the values of the expression for each $g\le 3$ and $r_i\le 6$.
See also the following table.
\[
\begin{array}{c|c|c}
g&\text{maximizing } r_i \text{ values}&\text{maximum}\\ \hline
0&\varnothing&416/15\\
1&(5)&688/5\\
2&(1,5)&702/5\\
3&(0,1,5),(1,1,4)&702/5 .
\end{array}
\]

Thus, every member of each clan has a charge of at most $702/5+O(1/n)$.
We set $\mu=\frac{702}{5}$.

\parag{Completing the proof.}
Above, we obtained an upper bound for the charge of each x-ving in a clan whose representative has at most $c(n+3)$ edges.
We now consider clans whose representatives have more than $c(n+3)$ edges.

Consider the charge on x-vings after the first charge redistribution step. 
Since every plane graph on $\pts^+$ has at most $3(n+3)-6=3n+3$ edges, for sufficiently large $n$ we have
\[
2a+\frac{4m_G-2d}{n}\leq 2a+12+\frac{12}{n}<14.
\]
By \eqref{eq:FirstRedist}, every x-ving of degree at least 14 has negative charge, and all other x-ving have charge smaller than $2^{12}\cdot14$. 
The second charge redistribution does not increase this upper bound.

There are at most $n\cdot\pg_c^{\ge}(\pts^+)$ clan representatives whose graphs have more than $c(n+3)$ edges. Since each clan has at most eight members, the total charge of all members of these clans is bounded above by $O\left(n\cdot\pg_c^{\ge}(\pts^+)\right)$.

We recall that $C\ge an\cdot \pg^+(n)$.
Both redistributions preserve total charge.
As in the proof of Lemma \ref{lem:simple-ss}, the number of x-vings of a point $p\in \pts$ is exactly $\pg(\pts^+\setminus \{p\})$.
Indeed, we can insert $p$ into each graph on $\pts^+\setminus \{p\}$ and connect it to every visible vertex. 
This process leads to all x-vings of $p$.
Combining the above leads to 
\[
   an\cdot \pg^+(n) \le C \le
   \left(\mu+O\left(\frac{1}{n}\right)\right)
   \sum_{p\in \pts}\pg(\pts^+\setminus\{p\})
   +
   O\left(n\cdot \pg_c^\ge(\pts^+)\right).
\]

To simplify the above, we note that $\sum_{p\in \pts}\pg(\pts^+\setminus\{p\})
   \le n\pg^+(n-1)$.

We also use Theorem \ref{th:ManyEdges} combined with Theorem \ref{thm:main-triangulations} to obtain that
\[
\pg_c^{\ge}(\pts^+)
=O^*\left(B(c)^{n+3}\cdot(300/11)^{n+3}\right) =O^*\left(B(c)^n\cdot(300/11)^n\right).
\]
By also dividing both sides of the above by $an$, we get that
\begin{equation} \label{eq:TwoTerms}
   \pg^+(n) \le
   \left(\frac{\mu}{a}+O\left(\frac{1}{n}\right)\right)
   \pg^+(n-1)
   +
   O^*\left(B(c)^n\cdot\left(\frac{300}{11}\right)^n\right).
\end{equation}

With the above in mind, we choose a value of $c$ that satisfies $\mu/a = 300B(c)/11$.
This leads to 
\[
\begin{aligned}
   c&\approx 2.050603797045924,\\
   a&=\frac{A-4c}{2}
     \approx 0.865459072574819,\\
   \frac{300B(c)}{11}=\frac{\mu}{a}
     &\approx 162.226042165457.
\end{aligned}
\]

Set $b=162.227$. 
Since $\mu/a<b$ and $300B(c)/11<b$, combining \eqref{eq:TwoTerms} with the induction hypothesis gives
\[ 
\pg^+(n)
\le \left(\frac{\mu}{a}+O\left(\frac{1}{n}\right)\right)
\alpha b^{n-1}+o(b^n)  \le \alpha b^n,
\]
for sufficiently large $n$. 
This completes the induction and the proof of the theorem.
\end{proof}

We now explain our choice of $A$. 
Treating $A$ as a variable, let $\mu(A)$ denote the maximum of the left-hand side of \eqref{eq:clan-bound} over all $g\leq 3$ and $0\leq r_i\leq 6$. 
For fixed $c$, we wish to minimize
\[
\frac{\mu(A)}{a}=\frac{2\mu(A)}{A-4c}.
\]
The tuples \((1,5)\) and \((1,1,4)\) yield the respective lower bounds
\[
\mu(A)\geq 99A-843
\qquad\text{and}\qquad
\mu(A)\geq\frac{153A-1239}{2}.
\]
For our choice of $c$ and $A>4c$, the first bound divided by $A-4c$ is increasing in $A$, while the second is decreasing. 
Equating the two bounds gives $A=149/15$. Since both bounds are attained at this value, as shown in \eqref{eq:clan-bound}, this choice minimizes $\mu(A)/a$.


\begin{thebibliography}{99}

\bibitem[BSA17]{Bern2017}
M. Bern, J. R. Shewchuk, and N. Amenta,
Triangulations and mesh generation,
in \emph{Handbook of Discrete and Computational Geometry},
Chapman and Hall/CRC, 2017, 763--785.

\bibitem[CDS13]{Cheng2013}
S.-W. Cheng, T. K. Dey, and J. R. Shewchuk,
\emph{Delaunay Mesh Generation},
Chapman \& Hall/CRC, Boca Raton, FL, 2013.

\bibitem[Che89]{Chew1989}
L. P. Chew,
Constrained Delaunay triangulations,
\emph{Algorithmica} \textbf{4} (1989), no. 1, 97--108.

\bibitem[DRS10]{DeLoera2010}
J. A. De Loera, J. Rambau, and F. Santos,
\emph{Triangulations: Structures for Algorithms and Applications},
Algorithms and Computation in Mathematics,
Springer-Verlag, Berlin, 2010.

\bibitem[GOT17]{GOThandbook}
J. E. Goodman, J. O'Rourke, and C. D. T\'oth (eds.),
\emph{Handbook of Discrete and Computational Geometry},
3rd ed., CRC Press, Boca Raton, FL, 2017.

\bibitem[HSS$^{+}$13]{Hoffmann2013}
M. Hoffmann, A. Schulz, M. Sharir, A. Sheffer, C. D. T\'oth, and E. Welzl,
Counting plane graphs: flippability and its applications,
in \emph{Thirty Essays on Geometric Graph Theory},
Springer, New York, 2013, 303--325.

\bibitem[HPS19]{HPS19}
C.\ Huemer, A.\ Pilz, and R.\ I.\ Silveira, 
A new lower bound on the maximum number of plane graphs using production matrices, \emph{Comput.\ Geom.} {\bf 84} (2019), 36--49.

\bibitem[LL86]{Lee1986}
D. T. Lee and A. K. Lin,
Generalized Delaunay triangulation for planar graphs,
\emph{Discrete Comput.\ Geom.} \textbf{1} (1986), no. 3, 201--217.

\bibitem[RW23]{Rutschmann2023}
D. Rutschmann and M. Wettstein,
Chains, Koch chains, and point sets with many triangulations,
\emph{J. ACM} \textbf{70} (2023), Art.\ 18.

\bibitem[SU00]{SUhandbook}
J.-R. Sack and J. Urrutia (eds.),
\emph{Handbook of Computational Geometry},
North-Holland, Amsterdam, 2000.

\bibitem[SS11]{Sharir2011}
M. Sharir and A. Sheffer,
Counting triangulations of planar point sets,
\emph{Electron. J. Combin.} \textbf{18} (2011), P70.

\bibitem[SS13]{Sharir2013a}
M. Sharir and A. Sheffer,
Counting plane graphs: cross-graph charging schemes,
\emph{Combin. Probab. Comput.} \textbf{22} (2013), 935--954.

\bibitem[SSW13]{Sharir2013}
M. Sharir, A. Sheffer, and E. Welzl,
Counting plane graphs: perfect matchings, spanning cycles, and Kasteleyn's technique,
\emph{J. Combin. Theory Ser. A} \textbf{120} (2013), 777--794.

\bibitem[SW06]{Sharir2006a}
M. Sharir and E. Welzl,
Random triangulations of planar point sets,
in \emph{Computational Geometry (SCG '06)},
ACM, New York, 2006, 273--281.

\end{thebibliography}
\end{document}